\documentclass{amsproc}%
\usepackage{graphicx}
\usepackage{amscd}
\usepackage{amsmath}
\usepackage{amsfonts}
\usepackage{amssymb}%
\theoremstyle{plain}

\numberwithin{equation}{section}

\begin{document}
\title[General invariant Cayley-Hamilton identities]{The coefficients of the general invariant Cayley-Hamilton identities for an
$n\times n$ matrix over an arbitrary ring.}
\author{Szilvia Homolya}
\address{Institute of Mathematics, University of Miskolc \\
3515 Miskolc-Egyetemv\'{a}ros, Hungary}
\email{szilvia.homolya@uni-miskolc.hu}
\author{Jen\H{o} Szigeti}
\address{Institute of Mathematics, University of Miskolc \\
3515 Miskolc-Egyetemv\'{a}ros, Hungary}
\email{jeno.szigeti@uni-miskolc.hu}
\thanks{The second named author was partially supported by the National Research,
Development and Innovation Office of Hungary (NKFIH) K138828}

\begin{abstract}
An $n\times n$ matrix $A\in\mathrm{M}_{n}(R)$ over an arbitrary unitary ring
$R$ satisfies the following invariant left and right Cayley-Hamilton
identities
\[
(\mu_{0}I_{n}+C(0))+(\mu_{1}I_{n}+C(1))A+\cdots+(\mu_{n-1}I_{n}+C(n-1))A^{n-1}%
+(n!I_{n}+C(n))A^{n}=0,
\]%
\[
(\mu_{0}I_{n}+D(0))+A(\mu_{1}I_{n}+D(1))+\cdots+A^{n-1}(\mu_{n-1}%
I_{n}+D(n-1))+A^{n}(n!I_{n}+D(n))=0,
\]
where the matrix coefficients $C(i),D(i)\in\mathrm{M}_{n}([R,R]),0\leq i\leq
n$ (with commutator sum entries) are canonically constructed from $A$\ and
$\mu_{0}+\mu_{1}x+\cdots+\mu_{n-1}x^{n-1}+n!x^{n}\in R[x]$\ is the so-called
symmetric characteristic polynomial of $A$. We prove that $C(n)=D(n)=0$ and
\[
C(i)-D(i)-AC(i+1)+D(i+1)A-A\mu_{i+1}+\mu_{i+1}A=0
\]
for all$-1\leq i\leq n$.

\end{abstract}
\maketitle

\noindent1. INTRODUCTION

\bigskip

\noindent The natural symmetrization of the determinant and the adjoint matrix
can serve as a starting point of a symmetric variant of the classical
determinant theory for square matrices over an arbitrary ring. The most
important feature of this approach is that it works for square matrices over
an arbitrary ring and especially over a Lie nilpotent ring.

\noindent The Grassmann (exterior) algebra%
\[
E=K\left\langle v_{1},v_{2},...,v_{i},...\mid v_{i}v_{j}+v_{j}v_{i}=0\text{
for all }1\leq i\leq j\right\rangle
\]
(over a field $K$) generated by the infinite sequence of anticommutative
indeterminates $(v_{i})_{i\geq1}$ is our basic example, which is Lie nilpotent
of index $2$. A ring is called Lie nilpotent of index $k\geq1$, if the left
normed commutator product%
\[
\lbrack\ldots\lbrack\lbrack x_{1},x_{2}],x_{3}],\ldots,x_{k+1}]=0
\]
is an identity on $R$.

\noindent The natural $\mathbb{Z}_{2}$-grading is $E=E_{0}\oplus E_{1}$ with
$E_{0}$ being the $K$-subspace (subalgebra) generated by the monomials of even
length and $E_{1}$ being the $K$-subspace generated by the monomials of odd length.

\noindent In the case of $\mathrm{char}(K)=0$, Kemer's pioneering work on the
T-ideals of associative algebras revealed the importance of the identities
satisfied by the full $n\times n$ matrix algebra $\mathrm{M}_{n}(E)$ and by
its subalgebra of $(n,t)$ supermatrices $\mathrm{M}_{n,t}(E)$.

\noindent Let $K\left\langle x_{1},x_{2},\ldots,x_{i},\ldots\right\rangle $
denote the polynomial $K$-algebra generated by the infinite sequence
$x_{1},x_{2},\ldots,x_{i},\ldots$\ of non-commuting indeterminates. The prime
T-ideals of this (free associative $K$-)algebra\ are exactly the T-ideals of
the identities satisfied by $\mathrm{M}_{n}(K)$ for $n\geq1$ (already proved
by Amitsur in [A]). The T-prime T-ideals are the prime T-ideals plus the
T-ideals of the identities of $\mathrm{M}_{n}(E)$ for $n\geq1$ and of
$\mathrm{M}_{n,t}(E)$ for $n-1\geq t\geq1$ (see [K]). Another remarkable
result is that for a sufficiently large $n\geq1$, any T-ideal contains the
T-ideal of the identities satisfied by $\mathrm{M}_{n}(E)$ (see [K]). The
above-mentioned algebras $\mathrm{M}_{n}(E)$ and $\mathrm{M}_{n,t}(E)$ served
as the main motivation for the development of the symmetric determinant.

\noindent For an $n\times n$ matrix $A$ over a Lie nilpotent ring $R$ of index
$k$, the mentioned symmetric approach can be used to exhibit an invariant
Cayley-Hamilton identity of the form%
\[
\lambda_{0}^{(k)}I_{n}+\lambda_{1}^{(k)}A+\cdots+\lambda_{n^{k}-1}%
^{(k)}A^{n^{k}-1}+\lambda_{n^{k}}^{(k)}A^{n^{k}}=0
\]
with left scalar coefficients $\lambda_{i}^{(k)}\in R$, $0\leq i\leq n^{k}$
and $\lambda_{n^{k}}^{(k)}=n\left\{  (n-1)!\right\}  ^{1+n+\cdots+n^{k-1}}$.
If $k=2$, then the following two important consequences can be derived:
$\mathrm{M}_{n}(E)$ is integral of degree $2n^{2}$ and $\mathrm{M}_{n,d}(E)$
is integral of degree $n^{2}$ over the even component $E_{0}$ of $E$ (see [S1,
S2, S4]). As we will see in detail in Section 3, for an $n\times n$ matrix
over an arbitrary ring, the use of the symmetric characteristic polynomial
yields a general left (and right) invariant Cayley-Hamilton identity (of
degree $n$)\ with certain special matrix coefficients (see [S3]).

\bigskip

\noindent2. THE\ SYMMETRIC\ DETERMINANT AND ADJOINT

\bigskip

\noindent In what follows an algebra $R$\ means a not necessarily commutative
unitary ring (or an algebra over a field), the notation for the full $n\times
n$ matrix algebra over $R$ is $\mathrm{M}_{n}(R)$ and $I_{n}\in\mathrm{M}%
_{n}(R)$ denotes the identity. The matrix $E_{i,j}\in\mathrm{M}_{n}(R)$ has
$1$ in the $(i,j)$ position and zeros in all other positions. Let
$\mathrm{S}_{n}=\mathrm{Sym}(\{1,\ldots,n\})$ denote the symmetric group of
all permutations of the set $\{1,2,\ldots,n\}$. If%
\[
A=[a_{i,j}]=\underset{1\leq i,j\leq n}{\sum}a_{i,j}E_{i,j}%
\]
is an $n\times n$ matrix over $R$, then%
\[
\mathrm{sdet}(A)=\underset{\tau,\rho\in\mathrm{S}_{n}}{\sum}\mathrm{sgn}%
(\rho)a_{\tau(1),\rho(\tau(1))}\cdots a_{\tau(t),\rho(\tau(t))}\cdots
a_{\tau(n),\rho(\tau(n))}%
\]%
\[
=\underset{\alpha,\beta\in\mathrm{S}_{n}}{\sum}\mathrm{sgn}(\alpha
)\mathrm{sgn}(\beta)a_{\alpha(1),\beta(1)}\cdots a_{\alpha(t),\beta(t)}\cdots
a_{\alpha(n),\beta(n)}%
\]
is called the symmetric determinant of $A$. If $R$\ is commutative, then
$\mathrm{sdet}(A)=n!\det(A)$, where $\det(A)$ denotes the ordinary (classical)
determinant of $A$.

\noindent The $(r,s)$-entry of the symmetric adjoint matrix $A^{\ast}%
=[a_{r,s}^{\ast}]$ of $A$ is defined as follows:%
\[
a_{r,s}^{\ast}=\underset{\tau,\rho}{\sum}\mathrm{sgn}(\rho)a_{\tau
(1),\rho(\tau(1))}\cdots a_{\tau(s-1),\rho(\tau(s-1))}a_{\tau(s+1),\rho
(\tau(s+1))}\cdots a_{\tau(n),\rho(\tau(n))}%
\]%
\[
=\underset{\alpha,\beta}{\sum}\mathrm{sgn}(\alpha)\mathrm{sgn}(\beta
)a_{\alpha(1),\beta(1)}\cdots a_{\alpha(s-1),\beta(s-1)}a_{\alpha
(s+1),\beta(s+1)}\cdots a_{\alpha(n),\beta(n)}\text{ },
\]
where the first sum is taken over all $\tau,\rho\in\mathrm{S}_{n}$ with
$\tau(s)=s$ and $\rho(s)=r$, while the second sum is taken over all
$\alpha,\beta\in\mathrm{S}_{n}$ with $\alpha(s)=s$ and $\beta(s)=r$. Clearly,
the $(r,s)$ entry of $A^{\ast}$ is exactly the signed symmetric determinant
$(-1)^{r+s}\mathrm{sdet}(A_{s,r})$\ of the $(n-1)\times(n-1)$\ minor $A_{s,r}%
$\ of $A$ arising from the deletion of the $s$-th row and the $r$-th column of
$A$. An immediate corollary is that for a commutative base ring $R$\ we have
$A^{\ast}=(n-1)!\mathrm{adj}(A)$, where $\mathrm{adj}(A)$ denotes the ordinary
adjoint of $A$.

\noindent If $R$ is commutative, then $\mathrm{tr}(AB)=\mathrm{tr}(BA)$\ for
all $A,B\in\mathrm{M}_{n}(R)$. In spite of the fact that this well-known trace
identity is no longer valid for matrices over a non-commutative ring, we still
have the following.

\bigskip

\noindent\textbf{A. Theorem} (see [SvW])\textbf{.}\textit{ The traces of the
product matrices }$A^{\ast}A$\textit{ and }$AA^{\ast}$\textit{ are both equal
to the symmetric determinant of }$A$\textit{:}%
\[
\mathrm{tr}(AA^{\ast})=\mathrm{sdet}(A)=\mathrm{tr}(A^{\ast}A).
\]

\bigskip

\noindent The next theorem of Domokos is about the invariant property of the
symmetric adjoint and determinant.

\bigskip

\noindent\textbf{B. Theorem} (see [D])\textbf{. }\textit{Let }$R$\textit{ be
an algebra over a field }$K$\textit{ of characteristic zero. If }%
$A\in\mathrm{M}_{n}(R)$\textit{ and }$P\in\mathrm{GL}_{n}(K)$\textit{ is
invertible, then }$(PAP^{-1})^{\ast}=PA^{\ast}P^{-1}$\textit{ and
}$\mathrm{sdet}(PAP^{-1})=\mathrm{sdet}(A)$\textit{.}

\bigskip

\noindent The symmetric (as well as the Lie nilpotent) version of classical
determinant theory rests on the following result.

\bigskip

\noindent\textbf{C. Theorem} (see [S1])\textbf{.}\textit{ For a matrix }%
$A\in\mathrm{M}_{n}(R)$\textit{ the entries of the left and the right
commutator parts}%
\[
C=nA^{\ast}A-\mathrm{tr}(A^{\ast}A)I_{n}=nA^{\ast}A-\mathrm{sdet}%
(A)I_{n}\mathit{\ }%
\]%
\[
D=nAA^{\ast}-\mathrm{tr}(AA^{\ast})I_{n}=nAA^{\ast}-\mathrm{sdet}(A)I_{n}%
\]
\textit{of }$A$\textit{\ are in the additive commutator subgroup }%
$[R,R]$\textit{ of }$R$\textit{ generated by the elements of the form
}$[u,v]=uv-vu$\textit{ with }$u,v\in R$\textit{. We also have }$\mathrm{tr}%
(C)=\mathrm{tr}(D)=0$\textit{.}

\bigskip

\noindent\textbf{Remarks.} We note that each entry of $C$ and $D$\ is a sum of
commutators of the form $\pm\lbrack a^{\prime},a^{\prime\prime}]$, where
$a^{\prime}$ and $a^{\prime\prime}$ are products of certain entries of $A$.
Using%
\[
A=\left[
\begin{array}
[c]{cc}%
a & b\\
c & d
\end{array}
\right]  \text{ and }A^{\ast}=\left[
\begin{array}
[c]{cc}%
d & -b\\
-c & a
\end{array}
\right]  ,
\]
the $2\times2$ case is illustrated in the following calculations.%
\[
\mathrm{sdet}(A)=ad+da-bc-cb,
\]%
\[
C=2A^{\ast}A-\mathrm{tr}(A^{\ast}A)I_{2}=2A^{\ast}A-\mathrm{sdet}%
(A)I_{2}=\left[
\begin{array}
[c]{cc}%
-[a,d]+[c,b] & 2[d,b]\\
2[a,c] & [a,d]-[c,b]
\end{array}
\right]  ,
\]%
\[
D=2AA^{\ast}-\mathrm{tr}(AA^{\ast})I_{2}=2AA^{\ast}-\mathrm{sdet}%
(A)I_{2}=\left[
\begin{array}
[c]{cc}%
\lbrack a,d]+[c,b] & 2[b,a]\\
2[c,d] & -[a,d]-[c,b]
\end{array}
\right]  .
\]

\newpage

\noindent3. THE\ LEFT AND RIGHT\ CAYLEY-HAMILTON\ IDENTITIES AS THE

CANONICAL GENERALIZATIONS\ OF\ THE\ CLASSICAL\ IDENTITY

\bigskip

\noindent Let $R[x]$ denote the ring of polynomials of the single commuting
indeterminate $x$, with coefficients in $R$. The symmetric characteristic
polynomial of $A$ is the symmetric determinant of the $n\times n$ matrix
$xI_{n}-A$ in $\mathrm{M}_{n}(R[x])$:%
\[
p(x)=\mathrm{tr}((xI_{n}-A)(xI_{n}-A)^{\ast})=\mathrm{tr}((xI_{n}-A)^{\ast
}(xI_{n}-A))=
\]%
\[
=\mathrm{sdet}(xI_{n}-A)=\mu_{0}+\mu_{1}x+\cdots+\mu_{n-1}x^{n-1}+\mu_{n}%
x^{n}.
\]
If $R$\ is commutative, then $p(x)=n!\det(xI_{n}-A)$ is the $n!$\ times
multiple of the ordinary characteristic polynomial. The following trace
expressions (Newton formulae) are well known for the ordinary determinant and
the ordinary characteristic polynomial of a $3\times3$ matrix $A\in
\mathrm{M}_{3}(K)$\ over a field:%
\[
6\det(A)=\mathrm{tr}^{3}(A)-3\mathrm{tr}(A)\mathrm{tr}(A^{2})+2\mathrm{tr}%
(A^{3}),
\]%
\[
6\det(xI_{3}-A)=6x^{3}-6\mathrm{tr}(A)x^{2}+3(\mathrm{tr}^{2}(A)-\mathrm{tr}%
(A^{2}))x-6\det(A).
\]
The transpose $A^{\top}$\ of $A$\ is used in the following symmetric analogues
of the above formulae.

\bigskip

\noindent\textbf{D. Theorem.} (see [SvW])\textbf{.}\textit{ If }$R$\textit{ is
an arbitrary ring and }$A\in\mathrm{M}_{2}(R)$\textit{, then the symmetric
analogues}%
\[
\mathrm{sdet}(A)=\mathrm{tr}^{2}(A)-\mathrm{tr}(A^{2})\text{\textit{ and}}%
\]%
\[
p(x)=\mu_{0}+\mu_{1}x+2x^{2}=\mathrm{sdet}(xI_{2}-A)=(\mathrm{tr}%
^{2}(A)-\mathrm{tr}(A^{2}))-2\mathrm{tr}(A)x+2x^{2}%
\]
\textit{of the classical }$2\times2$\textit{ Newton formulae hold. If }%
$A\in\mathrm{M}_{3}(R)$\textit{, then we have the following symmetric
analogues of the classical }$3\times3$\textit{ Newton formulae:}%
\[
\mathrm{sdet}(A)=\mathrm{tr}^{3}(A)-\mathrm{tr}(A)\cdot\mathrm{tr}%
(A^{2})-\mathrm{tr}(A\cdot\mathrm{tr}(A)\cdot A)-\mathrm{tr}(A^{2}%
)\cdot\mathrm{tr}(A)+\mathrm{tr}(A^{3})+\mathrm{tr}\left(  (A^{\top}%
)^{3}\right)  ,
\]%
\[
p(x)=\mu_{0}+\mu_{1}x+\mu_{2}x^{2}+6x^{3}=\mathrm{sdet}(xI_{3}-A)=
\]%
\[
=-\mathrm{sdet}(A)+3\{\mathrm{tr}^{2}(A)-\mathrm{tr}(A^{2})\}x-6\mathrm{tr}%
(A)x^{2}+6x^{3},
\]
\textit{where }$A^{\top}$\textit{\ denotes the transpose of }$A$\textit{.
Notice that we have}%
\[
\mathrm{sdet}(A)=6\det(A)\text{\textit{, }}\mathrm{tr}(A)\mathrm{tr}%
(A^{2})=\mathrm{tr}(A\cdot\mathrm{tr}(A)\cdot A)=\mathrm{tr}(A^{2}%
)\cdot\mathrm{tr}(A)\text{\textit{, }}\mathrm{tr}\left(  (A^{\top}%
)^{3}\right)  =\mathrm{tr}(A^{3})
\]
\textit{in the case of a commutative }$R$\textit{.}

\bigskip

\noindent\textbf{Remark.} For a not necessarily commutative ring $R$, the
identity $\mathrm{tr}\left(  (A^{\top})^{2}\right)  =\mathrm{tr}(A^{2})$ holds
for any $A\in\mathrm{M}_{n}(R)$, but $\mathrm{tr}\left(  (A^{\top}%
)^{3}\right)  =\mathrm{tr}(A^{3})$ is not valid even in the $2\times2$\ case.

\bigskip

\noindent\textbf{3.1. Theorem.}\textit{ The coefficients }$\mu_{0}$\textit{,
}$\mu_{n-1}$\textit{\ and }$\mu_{n}$\textit{\ of the symmetric characteristic
polynomial}%
\[
p(x)=\mathrm{sdet}(xI_{n}-A)=\mu_{0}+\mu_{1}x+\cdots+\mu_{n-1}x^{n-1}+\mu
_{n}x^{n}%
\]
\textit{of a matrix }$A\in\mathrm{M}_{n}(R)$ \textit{can be expressed as
follows: }$\mu_{0}=\mathrm{sdet}(-A)=(-1)^{n}\mathrm{sdet}(A)$\textit{, }%
$\mu_{n}=n!$\textit{ and }$\mu_{n-1}=-n!\mathrm{tr}(A)$\textit{.}

\bigskip

\noindent\textbf{Proof. }Since%

\[
\mathrm{sdet}(xI_{n}-A)=
\]%
\[
=\underset{\tau,\rho\in\mathrm{S}_{n}}{\sum}\mathrm{sgn}(\rho)(\delta
_{\tau(1),\rho(\tau(1))}x-a_{\tau(1),\rho(\tau(1))})\cdots(\delta
_{\tau(n),\rho(\tau(n))}x-a_{\tau(n),\rho(\tau(n))}),
\]
where $\delta_{i,j}=\left\{  \left[
\begin{array}
[c]{c}%
1\text{ if }i=j\\
0\text{ if }i\neq j
\end{array}
\right]  \right.  $, the expressions $\mu_{0}=\mathrm{sdet}(-A)=(-1)^{n}%
\mathrm{sdet}(A)$ and%
\[
\mu_{n}=\underset{\tau\in\mathrm{S}_{n}\rho=\mathrm{id}}{\sum}\mathrm{sgn}%
(\rho)(\delta_{\tau(1),\rho(\tau(1))}\cdots\delta_{\tau(t),\rho(\tau
(t))}\cdots\delta_{\tau(n),\rho(\tau(n))})=n!
\]
immediately follow from the above definition. Clearly, $x^{n-1}$ can appear in
the product%
\[
\mathrm{sgn}(\rho)(\delta_{\tau(1),\rho(\tau(1))}x-a_{\tau(1),\rho(\tau
(1))})\cdots(\delta_{\tau(n),\rho(\tau(n))}x-a_{\tau(n),\rho(\tau(n))})
\]
as%
\[
\mathrm{sgn}(\rho)(-a_{\tau(i),\rho(\tau(i))})x^{n-1},
\]
where $1\leq i\leq n$ is an integer and $\tau,\rho\in\mathrm{S}_{n}$ are
permutations with $\tau(t)=\rho(\tau(t))$ for all $t\in\{1,\ldots
,n\}\setminus\{i\}$. A direct consequence is $\tau(i)=\rho(\tau(i))$ and
$\rho=\mathrm{id}$. In view of $\mathrm{sgn}(\mathrm{id})=1$, the coefficient
of $x^{n-1}$\ in $\mathrm{sdet}(xI_{n}-A)$ is%
\[
\mu_{n-1}=\underset{\tau\in\mathrm{S}_{n}}{\sum}\left(  \underset{1\leq i\leq
n}{\sum}(-a_{\tau(i),\tau(i)})\right)  =\underset{\tau\in\mathrm{S}_{n}}{\sum
}(-\mathrm{tr}(A))=-n!\mathrm{tr}(A).\text{ }\square
\]
Unfortunately, the authors were not able to prove the following.

\bigskip

\noindent\textbf{3.2. Conjecture.}\textit{ The coefficients of the symmetric
characteristic polynomial}%
\[
p(x)=\mathrm{sdet}(xI_{n}-A)=\mu_{0}+\mu_{1}x+\cdots+\mu_{n-1}x^{n-1}+\mu
_{n}x^{n}%
\]
\textit{of a matrix }$A\in\mathrm{M}_{n}(R)$ \textit{can be expressed as
follows:}%
\[
\mu_{n-k}=\frac{n!}{k!}\underset{1\leq i_{1}<\cdots<i_{k}\leq n}{\sum}%
(-1)^{k}\mathrm{sdet}(G(i_{1},\ldots,i_{k})),
\]
\textit{where }$1\leq k\leq n-1$\textit{, the sum is taken over all strictly
increasing sequences }$1\leq i_{1}<\cdots<i_{k}\leq n$\textit{ of integers and
}%
\[
G(i_{1},\ldots,i_{k})=[g_{p,q}]=\left[
\begin{array}
[c]{ccccc}%
a_{i_{1},i_{1}} & a_{i_{1},i_{2}} & a_{i_{1},i_{3}} & \cdots & a_{i_{1},i_{k}%
}\\
a_{i_{2},i_{1}} & a_{i_{2},i_{2}} & a_{i_{2},i_{3}} &  & \vdots\\
a_{i_{3},i_{1}} & a_{i_{3},i_{2}} & a_{i_{3},i_{3}} &  & \\
\vdots & \ddots & \ddots & \ddots & a_{i_{k-1},i_{k}}\\
a_{i_{k},i_{1}} & \cdots &  & a_{i_{k},i_{k-1}} & a_{i_{k},i_{k}}%
\end{array}
\right]  \in\mathrm{M}_{k}(R)\text{\textit{,}}%
\]
\textit{is a }$k\times k$\textit{\ matrix with entries }$g_{p,q}%
=a_{i_{p},i_{q}}$\textit{, }$1\leq p,q\leq k$\textit{.}

\bigskip

\noindent\textbf{Remark.} If the base ring $R$\ is commutative, then
\[
\mathrm{sdet}(xI_{n}-A)=n!\mathrm{det}(xI_{n}-A)\text{ and }\mathrm{sdet}%
(G(i_{1},\ldots,i_{k}))=k!\mathrm{det}(G(i_{1},\ldots,i_{k}))
\]
and the above 3.2 would give the $n!$ multiple of the following known formula
concerning the coefficients of the ordinary characteristic polynomial
$\mathrm{det}(xI_{n}-A)=\mu_{0}+\mu_{1}x+\cdots+\mu_{n-1}x^{n-1}+x^{n}$:%
\[
\mu_{n-k}=(-1)^{k}\underset{\left\vert S\right\vert =k}{\sum}\mathrm{det}%
(A_{S}),
\]
where the sum runs over all subsets $S=\{i_{1},\ldots,i_{k}\}\subseteq
\{1,\ldots,n\}$ of size $k$, and $A_{S}$ is the $k\times k$ principal
submatrix formed by keeping only the rows and columns indexed by $S$.

\bigskip

\noindent The entries of the left commutator part%
\[
C(x)=n(xI_{n}-A)^{\ast}(xI_{n}-A)-\mathrm{sdet}(xI_{n}-A)I_{n}%
\]
and of the right commutator part%
\[
D(x)=n(xI_{n}-A)(xI_{n}-A)^{\ast}-\mathrm{sdet}(xI_{n}-A)I_{n}%
\]
of $xI_{n}-A$ are in the additive commutator subgroup $[R[x],R[x]]\subseteq
\lbrack R,R][x]$ of $R[x]$ generated by the elements of the form
$[f(x),g(x)]=f(x)g(x)-g(x)f(x)$ with $f(x),g(x)\in R[x]$. We also have
$\mathrm{tr}(C(x))=\mathrm{tr}(D(x))=0$. Notice that the above observations
directly follow from Theorem C.

\noindent The natural isomorphism between the rings $\mathrm{M}_{n}(R[x])$ and
$\mathrm{M}_{n}(R)[x]$ ensures that $C(x)$ and $D(x)$\ can be (uniquely)
written as (see [S3])%
\[
C(x)=C(0)+C(1)x+\cdots+C(n)x^{n}\text{ and }D(x)=D(0)+D(1)x+\cdots+D(n)x^{n},
\]
where $C(i),D(i)\in\mathrm{M}_{n}([R,R])$ and $\mathrm{tr}(C(i))=\mathrm{tr}%
(D(i))=0$\ for all $0\leq i\leq n.$ If $R$ is an algebra over a field $K$ of
characteristic zero, then the invariant properties of $p(x)$ and $C(x)$,
$D(x)$ (with respect to the conjugation by $P\in\mathrm{GL}_{n}(K)$) can be
easily derived from Theorem B. Now we are in a position to formulate an
invariant (as far as we know the broadest) generalization of the classical
Cayley-Hamilton identity for matrices over an arbitrary unitary ring.

\bigskip

\noindent\textbf{E. Theorem} (see [S3])\textbf{.}\textit{ The following left}%
\[
(\mu_{0}I_{n}+C(0))+(\mu_{1}I_{n}+C(1))A+\cdots+(\mu_{n-1}I_{n}+C(n-1))A^{n-1}%
+(n!I_{n}+C(n))A^{n}=0
\]
\textit{and right}%
\[
(\mu_{0}I_{n}+D(0))+A(\mu_{1}I_{n}+D(1))+\cdots+A^{n-1}(\mu_{n-1}%
I_{n}+D(n-1))+A^{n}(n!I_{n}+D(n))=0
\]
\textit{Cayley-Hamilton identities hold for }$A\in\mathrm{M}_{n}%
(R)$\textit{\ with matrix coefficients. If }$R$\textit{\ is commutative, then}%
\[
p(x)=n!\mathrm{\det}(xI_{n}-A)\text{\textit{ , }}C(0)=C(1)=\cdots
=C(n)=D(0)=D(1)=\cdots=D(n)=0
\]
\textit{and the above identities are the }$n!$\textit{\ times scalar multiples
of the classical Cayley-Hamilton identity for }$A$\textit{.}

\bigskip

\noindent Our main result reveals a connection among the left and right matrix
coefficients in Theorem E.

\bigskip

\noindent\textbf{3.3. Theorem.}\textit{ Let }$A\in\mathrm{M}_{n}(R)$\textit{
be an }$n\times n$\textit{ matrix. Then we have}%
\[
\{C(i)-D(i)\}-AC(i+1)+D(i+1)A-A\mu_{i+1}+\mu_{i+1}A=0
\]
\textit{ for all }$-1\leq i\leq n$\textit{\ in }$\mathrm{M}_{n}(R)$,
\textit{where }$C(x)=C(0)+C(1)x+\cdots+C(n)x^{n}$\textit{ and }%
$D(x)=D(0)+D(1)x+\cdots+D(n)x^{n}$\textit{ are the left and right commutator
parts of }$xI_{n}-A$\textit{ and }$p(x)=\mu_{0}+\mu_{1}x+\cdots+\mu
_{n-1}x^{n-1}+n!x^{n}\in R[x]$\textit{\ is the symmetric characteristic
polynomial of }$A$\textit{\ (notice that }$C(-1)=C(n+1)=D(-1)=D(n+1)=0$%
\textit{ and }$\mu_{n}=n!$\textit{, }$\mu_{n+1}=0$\textit{). We also have
}$C(n)=D(n)=0$\textit{ as well as }$C(n-1)=D(n-1)$.

\bigskip

\noindent\textbf{Proof. }Using the definitions%

\[
C(x)=n(xI_{n}-A)^{\ast}(xI_{n}-A)-p(x)I_{n}\text{ and }D(x)=n(xI_{n}%
-A)(xI_{n}-A)^{\ast}-p(x)I_{n},
\]
we obtain%
\[
n(xI_{n}-A)\{(xI_{n}-A)^{\ast}(xI_{n}-A)\}=(xI_{n}-A)(C(x)+p(x)I_{n})=
\]%
\[
=xC(x)+xp(x)I_{n}-AC(x)-Ap(x)
\]
and%
\[
n\{(xI_{n}-A)(xI_{n}-A)^{\ast}\}(xI_{n}-A)=\{D(x)+p(x)I_{n}\}(xI_{n}-A)=
\]%
\[
=D(x)x-D(x)A+p(x)xI_{n}-p(x)A.
\]
The associative identity%
\[
\{(xI_{n}-A)(xI_{n}-A)^{\ast}\}(xI_{n}-A)=(xI_{n}-A)\{(xI_{n}-A)^{\ast}%
(xI_{n}-A)\}
\]
implies%
\[
xC(x)+xp(x)I_{n}-AC(x)-Ap(x)=D(x)x-D(x)A+p(x)xI_{n}-p(x)A,
\]
whence%
\[
\{C(x)-D(x)\}x-AC(x)+D(x)A-Ap(x)+p(x)A=0\text{ \ \ \ }(\ast)
\]
follows. In view of $p(x)=\mu_{0}+\mu_{1}x+\cdots+\mu_{n-1}x^{n-1}+n!x^{n}$,%
\[
C(x)=C(0)+C(1)x+\cdots+C(n)x^{n}\text{ and }D(x)=D(0)+D(1)x+\cdots+D(n)x^{n},
\]
the comparison of the matrix coefficients of the power $x^{i+1}$\ in $(\ast
)$\ gives%
\[
\{C(i)-D(i)\}x^{i+1}-AC(i+1)x^{i+1}+D(i+1)Ax^{i+1}-A\mu_{i+1}x^{i+1}+\mu
_{i+1}Ax^{i+1}=0
\]%
\[
\{C(i)-D(i)\}-AC(i+1)+D(i+1)A-A\mu_{i+1}+\mu_{i+1}A=0\text{ \ \ }(\ast\ast)
\]
for all $-1\leq i\leq n$\ in $\mathrm{M}_{n}(R)$ (notice that
$C(-1)=C(n+1)=D(-1)=D(n+1)=0$ and $\mu_{n}=n!$, $\mu_{n+1}=0$).

\noindent In order to prove $C(n)=0$ (the proof of $D(n)=0$\ is
similar)\ consider the $(i,j)$ entry%
\[
c_{i,j}(x)=n\left\{  \overset{n}{\underset{t=1}{\sum}}s_{i,t}^{\ast}%
(x)\cdot(\delta_{t,j}x-a_{t,j})\right\}  -p(x)\delta_{i,j}%
\]
of $C(x)=n(xI_{n}-A)^{\ast}(xI_{n}-A)-p(x)I_{n}$, where
\[
\delta_{i,j}=\left\{  \left[
\begin{array}
[c]{c}%
1\text{ if }i=j\\
0\text{ if }i\neq j
\end{array}
\right]  \right.  \text{, }A=[a_{i,j}]\text{, }(xI_{n}-A)^{\ast}=\left[
s_{r,s}^{\ast}(x)\right]  \text{ and }xI_{n}-A=\left[  \delta_{i,j}%
x-a_{i.j}\right]  .
\]
Now%
\[
s_{i,t}^{\ast}(x)=\underset{\tau,\rho}{\sum}\mathrm{sgn}(\rho)(\delta
_{\tau(1),\rho(\tau(1))}x-a_{\tau(1),\rho(\tau(1))})\ldots
\]%
\[
\cdots(\delta_{\tau(t-1),\rho(\tau(t-1))}x-a_{\tau(t-1),\rho(\tau
(t-1))})(\delta_{\tau(t+1),\rho(\tau(t+1))}x-a_{\tau(t+1),\rho(\tau
(t+1))})\cdots
\]%
\[
\cdots(\delta_{\tau(n),\rho(\tau(n))}x-a_{\tau(n),\rho(\tau(n))})
\]
and the sum is taken over all $\tau,\rho\in\mathrm{S}_{n}$ with $\tau(t)=t$
and $\rho(t)=i$. Clearly, a summand in $s_{i,t}^{\ast}(x)$ contains the power
$x^{n-1}$ if and only if $\tau(k)=\rho(\tau(k))$ for all $k\in\{1,\ldots
,t-1,t+1,\ldots,n\}$, whence $\tau(t)=\rho(\tau(t))$ and $t=i$ follows. All
the other summands in $s_{i,t}^{\ast}(x)$ contain powers $x^{m}$ with $0\leq
m\leq n-2$. Thus the highest power $x^{n}$ in $c_{i,j}(x)$\ can appear only in
$ns_{i,i}^{\ast}(x)\cdot(\delta_{i,j}x-a_{i.j})-p(x)\delta_{i,j}$, but it can
only happen if $i=j$. Since the coefficient of $x^{n-1}\ $in $s_{i,i}^{\ast
}(x)$ is $(n-1)!$ (in the summation only the identity $\rho$ can give
$x^{n-1}$ and the number of $\tau$'s\ with $\tau(i)=i$ is $(n-1)!$), we obtain
that the coefficient of $x^{n}$ in $ns_{i,i}^{\ast}(x)\cdot(\delta
_{i,i}x-a_{i.i})-p(x)\delta_{i,i}$ is $n\cdot(n-1)!-n!=0$.

\noindent$C(n-1)=D(n-1)$ is a direct consequence of
$\{C(n-1)-D(n-1)\}-AC(n)+D(n)A=0$ and $C(n)=D(n)=0$. $\square$

\bigskip

\noindent The following sequence of identities is a more detailed explanation
of $(\ast\ast)$ in the above proof.%
\[
i=-1\Rightarrow-AC(0)+D(0)A-A\mu_{0}+\mu_{0}A=0,
\]%
\[
i=0\Rightarrow\{C(0)-D(0)\}-AC(1)+D(1)A-A\mu_{1}+\mu_{1}A=0,
\]%
\[
i=1\Rightarrow\{C(1)-D(1)\}-AC(2)+D(2)A-A\mu_{2}+\mu_{2}A=0,
\]%
\[
\vdots
\]%
\[
i=n-2\Rightarrow\{C(n-2)-D(n-2)\}-AC(n-1)+D(n-1)A-A\mu_{n-1}+\mu_{n-1}A=0,
\]%
\[
i=n-1\Rightarrow\{C(n-1)-D(n-1)\}-AC(n)+D(n)A=0,
\]%
\[
i=n\Rightarrow C(n)-D(n)=0.
\]

\bigskip

\noindent\textbf{3.4. Corollary.} \textit{If the commutator identity }%
$[u,\mu_{i+1}][v,\mu_{i+1}]=0$\textit{\ holds in }$R$\textit{\ for all
}$u,v\in R$\textit{ (e.g. if }$R$\textit{\ is Lie nilpotent of index }%
$2$\textit{) and }$A\in\mathrm{M}_{n}(R)$\textit{, then the product of any two
(not necessarily different) entries of the matrix}

\noindent$C(i)-D(i)-AC(i+1)+D(i+1)A$\textit{\ is zero and}%
\[
(C(i)-D(i)-AC(i+1)+D(i+1)A)^{2}=0
\]
\textit{for all }$-1\leq i\leq n$\textit{, where }$C(i),D(i)\in\mathrm{M}%
_{n}([R,R])$\textit{.}

\bigskip

\noindent\textbf{Proof.} In view of Theorem 3.3, each entry of
$C(i)-D(i)-AC(i+1)+D(i+1)A=A\mu_{i+1}-\mu_{i+1}A$ is a commutator of the form
$[a_{i,j},\mu_{i+1}]$. If $R$ satisfies $[u,\mu_{i+1}][v,\mu_{i+1}]=0$, then
$[a_{i_{1},j_{1}},\mu_{i+1}][a_{i_{2},j_{2}},\mu_{i+1}]=0$ follows for all

\noindent$1\leq i_{1},j_{1},i_{2},j_{2}\leq n$. $\square$

\bigskip

\noindent\textbf{Remark.} Using the associative property $(AA^{\ast
})A=A(A^{\ast}A)$ of matrix multiplication and a similar argument as in the
above proof of Theorem 3.3, we obtain $AC-DA=\mathrm{sdet}(A)A-A\mathrm{sdet}%
(A)$ for the left and right commutator parts $C,D\in\mathrm{M}_{n}([R,R])$ of
$A$.

\bigskip

\noindent4. THE\ LEFT AND RIGHT\ CAYLEY-HAMILTON\ IDENTITIES FOR\ $2\times2$\ MATRICES

\bigskip

\noindent\textbf{4.1. Theorem.}\textit{ For a matrix}%
\[
A=\left[
\begin{array}
[c]{cc}%
a & b\\
c & d
\end{array}
\right]  \in\mathrm{M}_{2}(R)
\]
\textit{the following left}%
\[
(\mu_{0}I_{2}+C(0))+\mu_{1}A+2A^{2}=2\left[
\begin{array}
[c]{cc}%
da-bc & db-bd\\
ac-ca & ad-cb
\end{array}
\right]  -2\mathrm{tr}(A)A+2A^{2}=0\text{ (L)}%
\]
\textit{and right}%
\[
(\mu_{0}I_{2}+D(0))+A\mu_{1}+2A^{2}=2\left[
\begin{array}
[c]{cc}%
ad-bc & -ab+ba\\
cd-dc & da-cb
\end{array}
\right]  -2A\mathrm{tr}(A)+2A^{2}=0\text{ (R)}%
\]
\textit{Cayley-Hamilton identities hold, where}%
\[
\mu_{0}=\mathrm{sdet}(-A)=\mathrm{sdet}(A)=\mathrm{tr}^{2}(A)-\mathrm{tr}%
(A^{2})\text{\textit{ and }}\mu_{1}=-2\mathrm{tr}(A).
\]

\bigskip

\noindent\textbf{Proof. }Using%
\[
A=\left[
\begin{array}
[c]{cc}%
a & b\\
c & d
\end{array}
\right]  \text{ and }A^{\ast}=\left[
\begin{array}
[c]{cc}%
d & -b\\
-c & a
\end{array}
\right]  ,
\]
we can perform the following calculations%
\[
2(xI_{2}-A)^{\ast}(xI_{2}-A)=2\left[
\begin{array}
[c]{cc}%
x-d & b\\
c & x-a
\end{array}
\right]  \cdot\left[
\begin{array}
[c]{cc}%
x-a & -b\\
-c & x-d
\end{array}
\right]  =
\]%
\[
=2\left[
\begin{array}
[c]{cc}%
x^{2}-(d+a)x+da-bc & db-bd\\
ac-ca & x^{2}-(a+d)x+ad-cb
\end{array}
\right]  \text{ and}%
\]%
\[
\mathrm{sdet}(xI_{2}-A)I_{2}=(2x^{2}-2(a+d)x+ad+da-bc-cb)I_{2}.
\]
Thus we have%
\[
C(x)=C(0)+C(1)x+C(2)x^{2}=2(xI_{2}-A)^{\ast}(xI_{2}-A)-\mathrm{sdet}%
(xI_{2}-A)I_{2}=
\]%
\[
=\left[
\begin{array}
[c]{cc}%
da-ad-bc+cb & 2db-2bd\\
2ac-2ca & ad-da-cb+bc
\end{array}
\right]  ,
\]
whence%
\[
C(0)=\left[
\begin{array}
[c]{cc}%
da-ad-bc+cb & 2db-2bd\\
2ac-2ca & ad-da-cb+bc
\end{array}
\right]  \text{, }C(1)=C(2)=0
\]
and%
\[
\mu_{0}I_{2}+C(0)=2\left[
\begin{array}
[c]{cc}%
da-bc & db-bd\\
ac-ca & ad-cb
\end{array}
\right]
\]
follow. Similar calculations give that%
\[
2(xI_{2}-A)(xI_{2}-A)^{\ast}=2\left[
\begin{array}
[c]{cc}%
x-a & -b\\
-c & x-d
\end{array}
\right]  \cdot\left[
\begin{array}
[c]{cc}%
x-d & b\\
c & x-a
\end{array}
\right]  =
\]%
\[
=2\left[
\begin{array}
[c]{cc}%
x^{2}-(d+a)x+ad-bc & -ab+ba\\
cd-dc & x^{2}-(a+d)x+da-cb
\end{array}
\right]  \text{ and}%
\]%
\[
D(x)=D(0)+D(1)x+D(2)x^{2}=2(xI_{2}-A)(xI_{2}-A)^{\ast}-\mathrm{sdet}%
(xI_{2}-A)I_{2}=
\]%
\[
=\left[
\begin{array}
[c]{cc}%
ad-da-bc+cb & -2ab+2ba\\
2cd-2dc & da-ad-cb+bc
\end{array}
\right]  ,
\]
whence%
\[
D(0)=\left[
\begin{array}
[c]{cc}%
ad-da-bc+cb & -2ab+2ba\\
2cd-2dc & da-ad-cb+bc
\end{array}
\right]  ,D(1)=D(2)=0
\]
and%
\[
\mu_{0}I_{2}+D(0)=2\left[
\begin{array}
[c]{cc}%
ad-bc & -ab+ba\\
cd-dc & da-cb
\end{array}
\right]
\]
follow. In view of Theorem E, we obtain the identities (L)\ and (R) as direct
consequences. $\square$

\bigskip

\noindent\textbf{Remark.} Using the calculations in the proof of 4.1, for a
matrix $A\in\mathrm{M}_{2}(R)$ one can check the equations $C(0)-D(0)=A\mu
_{1}-\mu_{1}A$ and $-AC(0)+D(0)A=A\mu_{0}-\mu_{0}A$ in Theorem 3.3.

\bigskip

\noindent REFERENCES

\bigskip

\noindent\lbrack A] S. A. Amitsur, \textit{The T-Ideals of the Free Ring}, J.
London Math. Soc. Vol. 30 (1955), 470--475.

\noindent\lbrack D] M. Domokos, \textit{Cayley-Hamilton theorem for }%
$2\times2$\textit{\ matrices over the Grassmann algebra}, J. Pure
Appl.~Algebra 133 (1998), 69-81.

\noindent\lbrack K] A. R. Kemer, \textit{Ideals of identities of associative
algebras}. Translated from the Russian by C. W. Kohls. Translations of
Math.~Monographs, 87. American Mathematical Society, Providence, RI, 1991.

\noindent\lbrack S1] J. Szigeti, \textit{New determinants and the
Cayley-Hamilton theorem for matrices over Lie nilpotent rings},
Proc.~Amer.~Math.~Soc.~125 (1997), 2245-2254.

\noindent\lbrack S2] J. Szigeti, \textit{On the characteristic polynomial of
supermatrices}, Israel J.~Math.~107 (1998), 229-235.

\noindent\lbrack S3] J. Szigeti, \textit{Cayley-Hamilton theorem for matrices
over an arbitrary ring}, Serdica Math.~J. 32 (2006), 269-276.

\noindent\lbrack S4] J. Szigeti, \textit{Integrality over fixed rings of
automorphisms in a Lie nilpotent setting}, J. Algebra 518 (2019), 198--210.

\noindent\lbrack SvW] J. Szigeti and L. van Wyk,\textit{ Determinants for
}$n\times n$\textit{ matrices and the symmetric Newton formula in the
}$3\times3$\textit{ case,} Linear Multilinear Algebra~ 62 (2014), 1076-1090.

\end{document}